\documentclass[a4paper,12pt,leqno]{amsart}
\usepackage{amsmath,amssymb,mathrsfs}
\usepackage{xcolor,hyperref}
\hypersetup{colorlinks=true,citecolor=black,linkcolor=black}
\newcommand{\h}{\hbox}
\newcommand{\q}{\quad}

\newcommand{\ms}{\par\medskip}
\newcommand{\sk}{\par\smallskip}

\newcommand{\msn}{\par\medskip\noindent}

\newcommand{\ges}{\geqslant}
\newcommand{\les}{\leqslant}
\newcommand{\one}{\hskip1pt}

\newcommand{\msum}{\hbox{$\sum$}}

\newcommand{\Q}{{\mathbb Q}}
\newcommand{\C}{{\mathbb C}}

\newcommand{\Z}{{\mathbb Z}}

\newcommand{\al}{\alpha}
\newcommand{\be}{\beta}
\newcommand{\ga}{\gamma}

\newcommand{\de}{\delta}

\newcommand{\la}{\lambda}

\newcommand{\Si}{\Sigma}

\newcommand{\pit}{\widetilde{\pi}}

\newcommand{\htt}{\widetilde{h}}

\newcommand{\Sp}{{\rm Sp}}

\newcommand{\tos}{\,{\to}\,}
\newcommand{\col}{\,{:}\,}
\newcommand{\eq}{\,{=}\,}
\newcommand{\defs}{\,{:=}\,}
\newcommand{\nes}{\,{\ne}\,}
\newcommand{\ins}{\,{\in}\,}
\newcommand{\sst}{\,{\subset}\,}
\newcommand{\stm}{\,{\setminus}\,}
\newcommand{\gess}{\,{\ges}\,}
\newcommand{\less}{\,{\les}\,}

\newcommand{\pl}{\one {+}\one}
\newcommand{\mi}{\one {-}\one}
\newcommand{\bl}{\bigl}
\newcommand{\br}{\bigr}

\newcommand{\ssb}{\raise.15ex\h{${\scriptscriptstyle\bullet}$}}
\newcommand{\ssc}{\,\raise.15ex\h{${\scriptstyle\circ}$}\,}

\newcommand{\simto}{\,\,\rlap{\hskip1.5mm\raise1.4mm\hbox{$\sim$}}\hbox{$\longrightarrow$}\,\,}

\makeatletter
\renewcommand\section{\@startsection{section}{1}{0pt}{-3ex plus -1ex minus -.2ex}{2.3ex plus.2ex}{\centering\normalfont\bfseries}}
\makeatother
\theoremstyle{plain}
\newtheorem{thm}{Theorem}[section]

\newtheorem{ithm}{Theorem}

\theoremstyle{definition}
\newtheorem{rem}{Remark}[section]

\newtheorem{dft}{Definition}[section]
\newtheorem{ex}{Example}[section]

\begin{document}
\title{Some remarks on Hertling's conjecture on variance}
\author[S.-J. Jung]{Seung-Jo Jung}
\address{S.-J. Jung : Department of Mathematics Education, and Institute of Pure and Applied Mathematics, Jeonbuk National University, Jeonju, 54896, Korea}
\email{seungjo@jbnu.ac.kr}
\author[I.-K. Kim]{In-Kyun Kim}
\address{I.-K. Kim : June E Huh Center for Mathematical Challenges, Korea Institute for Advanced Study, 85 Hoegiro Dongdaemun-gu, Seoul 02455, Korea}
\email{soulcraw@kias.re.kr}
\author[M. Saito]{Morihiko Saito}
\address{M. Saito : RIMS Kyoto University, Kyoto 606-8502 Japan}
\email{msaito@kurims.kyoto-u.ac.jp}
\author[Y. Yoon]{Youngho Yoon}
\address{Y. Yoon : Department of Mathematics, Chungbuk National University, Cheongju-si, Chungcheongbuk-do, 28644, Korea}
\email{mathyyoon@gmail.com}
\thanks{This work was partially supported by National Research Foundation of Korea (the first author: RS-2026-25472637, the second author: NRF-2023R1A2C1003390 and NRF-2022M3C1C8094326, and the fourth author: RS-2023-00245670).}
\begin{abstract} We show that there are at least eight families $\{f^{(m)}_{e,p}\}$ (with $(e,p)\in E_m\times{\mathbb Z}_{>0}$ and $m\in[1,8]$) of counterexamples to Hertling's conjecture on the variance of spectrum, including the two polynomials by Becerra, Katzarkov, Lupercio (but not the one by Ma for the moment), where the $E_m$ are infinite subsets of ${\mathbb Z}_{>0}$ whose compliment may be infinite. Each $f^{(m)}_{e,p}$ is a polynomial in $x,y,z,w$ of the form $\widetilde{h}+g+w^{d+p}$, where $\widetilde{h}=h\bigl(\tfrac{x}{w^{r_1}},\tfrac{y}{w^{r_2}},\tfrac{z}{w^{r_3}}\bigr)w^d$ with $h$ a nearly Brieskorn-Pham polynomial of loop or chain type, and $g+w^d$ is a weighted homogeneous polynomial in $x,y,z,w$ of weights $\tfrac{r_1}{d},\tfrac{r_2}{d},\tfrac{r_3}{d},\tfrac{1}{d}$ having an isolated singularity at 0 with $r_i,d,p\in{\mathbb Z}_{>0}$. This follows immediately from the Yomdin-Steenbrink formula for spectrum by using only an elementary property of the third Bernoulli polynomial $B_3(x)$ without employing any complicated theories as in their papers.
\end{abstract}
\maketitle

\section*{Introduction}

Let $f\in\C\{x\}$ be a convergent power series having an isolated singularity at 0 with $f(0)\eq0$, where $x\eq(x_1,\dots,x_n)$ is a local coordinate system. (We may assume $f$ is a polynomial by the finite determinacy, see for instance \cite{GLS}.) We have the canonical mixed Hodge structure on the Milnor fiber cohomology in a compatible way with the action of the semi-simple part of monodromy, see \cite{St1}. The {\it spectrum\one} $\Sp_f(t)\eq\msum_{i=1}^{\mu}\,t^{\al_i}$ (with $\mu$ the Milnor number) is a fractional power polynomial, where the $\al_i$ are {\it weakly increasing\one} positive rational numbers, called the {\it spectral numbers,} and their multiplicities are defined by the dimensions of graded pieces of the Hodge filtration $F$ on eigenspaces of the semi-simple part of the monodromy, so the $\al_i$ are logarithms (divided by $2\pi\sqrt{-1}$) of the eigenvalues of monodromy whose integer part is determined by the Hodge filtration.
\sk
Hertling studied the variance
\begin{equation*}
{\rm Var}_f:=\tfrac{1}{\mu}\one\msum_{i=1}^{\mu}\,(\al_i\mi\tfrac{n}{2})^2,
\end{equation*}
where $\tfrac{1}{\mu}\one\msum_{i=1}^{\mu}\,\al_i\eq\tfrac{n}{2}$. He conjectured the inequality
\begin{equation}\label{1}
{\rm Var}_f\les\tfrac{1}{12}(\al_{\mu}\mi\al_1),
\end{equation}
(where $\al_{\mu}\eq n\mi\al_1$), and proved the equality in the weighted homogeneous case \cite{He}. At that time the third author was trying to type an old manuscript on a combinatorial formula for the spectral numbers of irreducible plane curves. He thought that a counterexample could be obtained by using it, but finally he got a proof instead \cite{irr}. The conjecture was then shown in the case $n\eq2$, see \cite{Bre1}, \cite{Bre2}, but still open for $n\gess3$, where many people seemed to have an impression that it would be rather difficult to discover a counterexample.
\sk
It was then quite surprising that an example was announced by Becerra, Katzarkov and Lupercio \cite{BKL1}, \cite{BKL2}. Their writing style is however very rapid and concise. It seems difficult to follow their arguments precisely, since they seem to employ a ``geometric" argument perhaps coming from eighteenth-century mathematics about Bernoulli polynomials in \cite[(1.1)]{BKL2}, which can be replaced with a {\it completely elementary\one} ``algebraic" one by using $B_3(x)$ (which does not seem to appear explicitly in \cite{BKL1}, \cite{BKL2}, see Remark~\ref{R2.1}), and apply lots of highly nontrivial theories whose roles in the proof do not seem to be sufficiently clarified. Moreover English does not seem very clear to everybody, for instance ``the line of constants (or constant functions) on a transverse Milnor fibre", where ``the line of constants" seems to mean the 0th cohomology; however this is {\it not\one} included in the Milnor cohomology from the beginning and rather the ``absence" of the monodromy 1-eigenspace seems crucial for a non-expert of representation theory. Here a source of confusion seems to be that the term ``Grothendieck group" never appears in their papers, although it is employed in the most essential way for the proof. Note also that the contribution from the 0th cohomology {\it always\one} exists independently of $f$, and the problem is to find an example where the absolute value of the contribution from the remaining part is {\it smaller\one} than it.
\sk
Finally it turns out that only the {\it Yomdin-Steenbrink formula\one} (\cite{St2}, \cite{scon}) is \h{\it essential\one} for the proof, and the rest consists of {\it elementary formula conversions using the Bernoulli polynomials\one} $B_2(x),B_3(x)$. Generalizing \cite{BKL1}, \cite{BKL2}, we can deduce the following.

\begin{ithm} \label{T1}
Let $e$ be an integer with $e\gess3$. Set $a\eq e$, $b\eq 2e\mi1$, $c\eq2e$, $d\eq 2e{+}1$, and
\begin{equation*}
f^{(1)}_{e,p}\eq x^ayw^{c-a}\pl y^bzw^{c-b}\pl xz^c\pl \ga x^d\pl\ga'y^d\pl\ga''z^d\pl w^{d+p}\q\h{with}\,\,\,p\gess1,
\end{equation*}
where $\ga,\ga',\ga''\ins\C^*$ are sufficiently general. Then \eqref{1} does not hold.
\end{ithm}

(In this case $\ga''$ can be zero since $d\eq c\pl1$.) The polynomial $f^{(1)}_{e,p}$ is semi-homogeneous and its lowest homogeneous part $f^{(1)}_{e,p}\mi w^{d+p}$ has degree $d\eq2e{+}1$. It has the singular locus $\{x\eq y\eq z\eq0\}$. Its restriction to $\{w\eq1\}$ is a semi-weighted-homogeneous deformation of a nearly Brieskorn-Pham polynomial of {\it loop\one} type, whose minimal spectral number {\it coincides\one} with that of $f^{(1)}_{e,p}$. Its monodromy eigenspaces have dimension 1 or 0, and its Milnor number coincides with the order of the monodromy minus one (corresponding to the monodromy 1-eigenspace), see Remark~\ref{R2.2}. In the case $e\eq3$ as in \cite{BKL1}, \cite{BKL2}, we can confirm the computation of variance in this paper using a code of singular \cite{Sing} for the spectrum of Newton nondegenerate convenient polynomials in \cite{simp}. There is a much simpler code in the case the Yomdin-Steenbrink formula can be utilized, and this says that a polynomial in \cite[example 3.3]{BKL2} is also a counterexample (which is extendable to a family of semi-homogeneous polynomials whose lowest degrees are divisible by 8), see Theorem~\ref{T3.1}. Extending further this, we get the following.

\begin{ithm} \label{T2}
There are at least eight families $\{f^{(m)}_{e,p}\}$ $($with $(e,p)\ins E_m{\times}\Z_{>0}$ and $m\ins[1,8])$ of counterexamples to Hertling's conjecture on spectral variance, including the two examples by Becerra, Katzarkov, Lupercio, where the $E_m$ are infinite subsets of $\Z_{>0}$ and its complements can be infinite. Each example $f^{(m)}_{e,p}$ is a polynomial in $x,y,z,w$ of the form $\widetilde{h}\pl g\pl w^{d+p}$. Here $\widetilde{h}\eq h\bl(\tfrac{x}{w^{r_1}},\tfrac{y}{w^{r_2}},\tfrac{z}{w^{r_3}}\br)w^d$ with $h$ a nearly Brieskorn-Pham polynomial of loop or chain type, $g{+}w^d$ is a weighted homogeneous polynomial of weights $\tfrac{r_1}{d},\tfrac{r_2}{d},\tfrac{r_3}{d},\tfrac{1}{d}$ having an isolated singularity at the origin with $d,p\ins\Z_{>0}$, and $(r_1,r_2,r_3)$ can be $(1,1,1)$, $(2,2,1)$, $(4,2,1)$, $(6,2,1)$, $(6,3,1)$.
\end{ithm}

This follows from Theorems~\ref{T1} and \ref{T3.1} as well as Examples in Section~\ref{S3} extending some arguments in \cite{BKL1}, \cite{BKL2}.
There are many {\it isolated\one} examples including the one in \cite{Ma}, which seems to be the unique example not belonging to $\{f^{(2)}_{e,p}\}$ in Example~\ref{E31} with $(r_1,r_2,r_3)\eq(4,2,1)$ and such that $h$ is a nearly Brieskorn-Pham polynomial of loop type with degree at most 150. (The argument in \cite{Ma} may be related to \cite{scon} via \cite[Section 4]{simp}.) They are families over $\Z_{>0}$ indexed by $p$, but not over $E\one{\times}\one\Z_{>0}$ with $E$ an infinite subset of $\Z_{>0}$. It seems rather difficult to predict which example can be extended to a family over $E{\times}\Z_{>0}$ in general.

\tableofcontents
\numberwithin{equation}{section}

\section{Yomdin-Steenbrink formula} \label{S1}

For simplicity, let $f\ins\C[x]$ be a {\it homogeneous\one} polynomial in $n$ variables of degree $d$ whose singular locus $\Si$ is a {\it smooth line.} Let $\ell$ be a linear function such that $f|_{\ell=0}$ has an {\it isolated\one} singularity at 0. Then $f\pl\ell^r$ with $r\gess d$ has an isolated singularity at 0 (replacing $\ell$ by $c\one\ell$ with $c\ins\C^*$ sufficiently general if $r\eq d$).
Let $\Sp_{f+\ell^r,0}(t)$, $\Sp_{f,0}(t)$ be the spectrum of $f\pl\ell^r$, $f$ at 0, see \cite{St1}, \cite{St2}, \cite{scon}, \cite{DS}.
\sk
Let $\al_j$ with $j\ins[1,\mu]$ be the spectral numbers of $f|_{\ell=1}$, where $\mu$ is the Milnor number. It is well known that the horizontal monodromy along a loop on $\Si\stm\{0\}$ coincides with $T^{-d}$. (This is verified by taking a blowup $\rho$ at 0, since the exceptional divisor has multiplicity $d$ in $\rho^*\!f$.) Put $\beta_i\defs1\mi\{d\al_i\}$ with $\{\ga\}\defs\ga\mi\lfloor\ga\rfloor$ for $\ga\ins\Q$. The Yomdin-Steenbrink formula (conjectured in \cite{St2}) asserts the following (which does not seem to be quoted properly in \cite{BKL1}, \cite{BKL2}, see Remark~\ref{R1.1}).

\begin{thm}[{\cite[(0.1) and Theorem 2.5]{scon}}] \label{T1.1}
For $r\gess d$, we have the equality
\begin{equation} \label{1.1}
\Sp_{f+\ell^r}(t)=\Sp_f(t)+\msum_{i=1}^{\mu}\,\msum_{k=0}^{r-1}\,t^{\al_i+(\be_i+k)/r}.
\end{equation}
\end{thm}

\begin{rem} \label{R1.1}
Let $\pi\col\C^n\tos\C^2$ be a morphism defined by $\pi^*t\eq f$, $\pi^*s\eq\ell$. The image of the singular locus of $\pi$ is the union of $\{t\eq c_js^d\}$ with $c_j\ins\C$. (This can be shown for instance by considering $\pit$ with $\pit^*t\eq f$, $\pit^*s\eq\ell^r$.) So the {\it range\one} $R$ in \cite[Theorem 2.5]{scon} coincides with $d$. (This point does not seem to be explained sufficiently in \cite{BKL1}, \cite{BKL2}.)
\end{rem}

\begin{rem} \label{R1.2}
Theorem~\ref{T1.1} is extendable to a weighted homogeneous case as in Theorem~\ref{T2}. For the horizontal monodromy and the range of $r$, the assertions can be reduced to the homogeneous case using a composition of ramified cyclic coverings, since the relative weights $r_i$ are integers and $r_4\eq1$.
\end{rem}

\section{Proof of Theorem~\ref{T1}} \label{S2}
Set $f\defs f^{(1)}_{e,p}\mi w^{d+p}$, $\ell\defs w$ with $p\ins\Z_{>0}$. The conditions in Section~\ref{S1} are satisfied. Comparing the equality \eqref{1.1} for $r\eq d$ and $d{+}p$, we get
\begin{equation}\label{2.1}
\begin{aligned}
\Sp_{f^{(1)}_{e,p}}(t)&+\msum_{i=1}^{\mu}\,\msum_{k=0}^{d-1}\,t^{\al_i+(\be_i+k)/d}\\={}\Sp_{f+w^d}(t)&+\msum_{i=1}^{\mu}\,\msum_{k=0}^{d+p-1}\,t^{\al_i+(\be_i+k)/(d+p)}.
\end{aligned}
\end{equation}
Since $f\pl w^d$ is homogeneous of degree $d$ and has an isolated singularity at 0, we have
\begin{equation*}
\Sp_{f+w^d}(t)\eq(t-t^{1/d})^4/(t^{1/d}-1)^4.
\end{equation*}
The minimal spectral number $\al_{g,1}$ of $g$ is $\tfrac{4}{d}$ (and this holds also for $f\pl w^d$), see for instance \cite{exp}. Put
\begin{equation*}
\de_{f^{(1)}_{e,p}}:={\rm Var}_{f^{(1)}_{e,p}}-\tfrac{1}{12}(4\mi\tfrac{8}{d}),
\end{equation*}
(using $\al_{\mu}\eq4{-}\al_1$), and similarly for $\de_{f+w^d}$. Recall that the latter {\it vanishes\one} by \cite{He}. Set
\begin{equation*}
\begin{aligned}
S_{i,r}&:=\msum_{k=0}^{r-1}\,\bl(\al_i\pl\tfrac{1}{r}(\be_i\pl k)\mi2\br)^2,\\ S_r&:=\msum_{i=1}^{\mu}\,S_{i,r}.
\end{aligned}
\end{equation*}
From \eqref{2.1} we then deduce
\begin{equation}\label{2.2}
\mu_{f^{(1)}_{e,p}}\de_{f^{(1)}_{e,p}}=S_{d+p}-S_d-\tfrac{p\mu}{12}(4\mi\tfrac{8}{d}),
\end{equation}
by considering $S_r\mi\tfrac{r\mu}{12}(4\mi\tfrac{8}{d})$ for $r\eq d$, $d{+}p$ (since $\de_{f+w^d}\eq0$). We verify that
\begin{equation}\label{2.3}
\begin{aligned}
&\msum_{k=0}^{r-1}\,\bl(a\mi\tfrac{3}{2}\pl\tfrac{k}{r}\pl\tfrac{b}{r}\mi\tfrac{1}{2}\br)^2\\={}&\msum_{k=0}^{r-1}\,\bl((a\mi\tfrac{3}{2})^2\pl 2(a\mi\tfrac{3}{2})(\tfrac{k}{r}\pl\tfrac{b}{r}\mi\tfrac{1}{2})+(\tfrac{k}{r}\pl\tfrac{b}{r}\mi\tfrac{1}{2})^2\br)\\
={}&r(a\mi\tfrac{3}{2})^2\pl (a\mi\tfrac{3}{2})\bl((r{-}1)\pl (2b\mi r)\br)\pl \tfrac{r}{12}+\tfrac{1}{r}B_2(b),
\end{aligned}
\end{equation}
with $a\eq\al_i$, $b\eq\be_i$, and $B_2(x)\defs x^2\mi x\pl \tfrac{1}{6}$ (the second Bernoulli polynomial). For the last equality, see Remark~\ref{R2.1}.
These imply 
\begin{equation}\label{2.4}
\begin{aligned}
S_{i,r+p}-S_{i,r}&=p(\al_i\mi\tfrac{3}{2})^2+\tfrac{p}{12}-\tfrac{p}{d(d+p)}B_2(\be_i),\\
S_{r+p}-S_r&=\tfrac{p\mu}{12}(3\mi\tfrac{8}{d})+\tfrac{p\mu}{12}-\tfrac{p}{d(d+p)}\one\msum_{i=1}^{\mu}\,B_2(\be_i),
\end{aligned}
\end{equation}
where $3\mi \tfrac{8}{d}\eq3\mi2\al_{h,1}$, $4\mi \tfrac{8}{d}\eq4\mi2\al_{f^{(1)}_{e,p},1}$.
(These give some more details to corresponding arguments in \cite[Section 2.2]{BKL2}.)
In view of \eqref{2.2} we thus get
\begin{equation}\label{2.5}
\mu_{f^{(1)}_{e,p}}\de_{f^{(1)}_{e,p}}=-\tfrac{p}{d(d+p)}\one\msum_{i=1}^{\mu}\,B_2(\be_i).
\end{equation}
\sk
Since $B_2(1{-}x)\eq B_2(x)$, we have
\begin{equation*}
B_2(\be_i)\eq B_2(\{d\al_i\}),
\end{equation*}
where $d\eq c{+}1\eq 2e{+}1$. The order of monodromy $n$ is given by $4e^3{-}2e^2{+}1\,({=}\,\mu\pl1)$, see Remark~\ref{R2.2}. (Note that the number of variables is 4 in this section.) This is divisible by $d\eq2e{+}1$ with quotient $q\defs2e^2{-}2e{+}1$.
\sk
By \eqref{2.11} each $\la$-eigenspace has {\it only one\one} spectral number for $\la^n\eq1$ with $\la\nes1$. We verify that the decimal part $\{d\al_i\}$ {\it depends only on\one} the class $[\al_i]\ins\Q/\Z$, that is, on the {\it monodromy eigenvalue, so the integer part of $\al_i$ can be neglected.} We can thus replace the spectral numbers $\{\al_i\}$ by $\{j/n\}$ with $j\ins\{1,\dots,n{-}1\}$ {\it for the computation of\one} \eqref{2.5}. (Here A'Campo's formula is never needed as in the second version of \cite{BKL2}.) Up to multiplication by $\tfrac{p}{d(d+p)}$, it is then enough to calculate
\begin{equation}\label{2.6}
-d\,\msum_{j=0}^{q-1}\,B_2(j/q)+B_2(0).
\end{equation}
(The explanation of this part in \cite{BKL2} using implicitly the ``Grothendieck group" in the most essential way does not seem quite easy to follow for a non-expert of representation theory.)
We see that the summation of $B_2(j/q)$ is given as
\begin{equation}\label{2.7}
\begin{aligned}
\msum_{j=0}^{q-1}\,B_2(j/q)&=\bl(q^3\mi\tfrac{3}{2}q^2\pl\tfrac{1}{2}q\br)/3q^2-(q^2\mi q)/2q+q/6\\&=1/6q,
\end{aligned}
\end{equation}
using $B_3(q)$, see Remark~\ref{R2.1}. (It seems unclear how $B_3(x)$ can be avoided in \cite{BKL1}, \cite{BKL2}.) Hence \eqref{2.6} is equal to
\begin{equation*}
-(2e{+}1)\big/6(2e^2{-}2e{+}1)+1/6=(e^2{-}2e)\big/3q>0.
\end{equation*}
So the assertion follows.

\begin{rem} \label{R2.1}
Let $B_3(x)\eq x^3\mi\tfrac{3}{2}x^2\pl\tfrac{1}{2}x$ (the third Bernoulli polynomial). This does not seem to be employed explicitly in \cite{BKL1}, \cite{BKL2}. One can easily verify the equality
\begin{equation}\label{2.8}
\tfrac{1}{3}B_3(r)\eq\msum_{k=0}^{r-1}\,k^2,
\end{equation}
by simply calculating $B_3(x{+}1)\mi B_3(x)$. This implies that
\begin{equation}\label{2.9}
\begin{aligned}
&\msum_{k=0}^{r-1}\,\bl(\tfrac{k}{r}\pl\tfrac{b}{r}\mi\tfrac{1}{2}\br)^2\\
={}&\msum_{k=0}^{r-1}\,\tfrac{1}{r^2}\br(k^2\pl(2b{-}r)k\pl\tfrac{1}{4}(2b{-}r)^2\br)\\
={}&\tfrac{1}{r^2}\bl(\tfrac{1}{3}r^3\mi \tfrac{1}{2}r^2\pl \tfrac{1}{6}r\br)\pl\tfrac{1}{2r}(2b{-}r)(r{-}1)\pl\tfrac{1}{4r}(2b{-}r)^2\\
={}&\tfrac{1}{12}r\pl\tfrac{1}{r}(b^2{-}b{+}\tfrac{1}{6}).
\end{aligned}
\end{equation}
We thus get a {\it completely elementary\one} ``algebraic" proof of \cite[(1.1)]{BKL2}. (Here Raabe's formula is not absolutely needed for the proof, see for instance \cite[Proposition 2.1]{Ko} for a proof of it.)
\end{rem}

\begin{rem} \label{R2.2}
Set $h\defs x^ay\pl y^bz\pl xz^c$ with $a,b,c$ as in Theorem~\ref{T1}. This may be called a nearly Brieskorn-Pham polynomial of {\it loop\one} type, see \cite{sem}. It is called a non-degenerate invertible polynomial or potential of loop type in mirror symmetry, see for instance \cite{Kre}, \cite{EG}. Its spectral numbers coincide with those of the restriction of $f^{(1)}_{e,p}$ to $\{w\eq1\}$ (which is a semi-weighted-homogeneous deformation of $h$) by an argument similar to \cite[Proposition 3.3]{exp}.
\sk
The weights $\tfrac{w_1}{w_0}$, $\tfrac{w_2}{w_0}$, $\tfrac{w_3}{w_0}$ of the weighted homogeneous polynomial $h$ is given by
\begin{equation*}
w_0\eq4e^3\mi2e^2\pl1,\,\,w_1\eq 4e^2\mi4e\pl1,\,\,w_2\eq2e^2\mi e\pl1,\,\,w_3\eq2e^2\mi3e\pl2.
\end{equation*}
This can be verified for instance using Macaulay2 as follows.
\ms
\vbox{\small\tt\pv@R=QQ[e]; T=frac R; a=e; c=2*a; b=c-1; B=matrix{{1,1,1}};@
\pv@A=matrix{{a,1,0},{0,b,1},{1,0,c}}; C=inverse(A)*(transpose B)@}
\msn
We can get moreover
\begin{equation}\label{2.10}
\begin{aligned}
&\al_1=(w_1\pl w_2\pl w_3)/w_0\eq4/(2e\pl1),\\
&\mu_h=(w_0/w_1\mi1)(w_0/w_2\mi1)(w_0/w_3\mi1)=w_0\mi1,
\end{aligned}
\end{equation}
as a consequence of Steenbrink formula \cite{St1}, see also \cite[Remark 1.5]{JKSY1}.
Here we have $(w_0,w_3)\eq1$, since $w_0\eq2e\mi3$ mod $(w_3)$, and $w_3\eq2$ mod $(2e\mi3)$. So the order $n$ of the monodromy is equal to $w_0\eq\mu_h\pl1$. This implies that
\begin{equation}\label{2.11}
\dim H^2(F_{\!h},\C)_{\la}=1\q\h{for}\,\,\,\la^n\eq1,\,\,\la\nes1\q\h{with}\q H^2(F_{\!h},\C)_1=0,
\end{equation}
where $F_{\!h}\defs\{h\eq1\}\sst\C^3$ is the Milnor fiber of $h$ (and the subscript $_{\la}$ means the $\la$-eigenspace of the monodromy, which is the inverse of the Milnor monodromy, see \cite{DS}).
This can be verified by taking the quotient variety $V$ of the affine Milnor fiber $F_{\!h}$ by the action of {\it geometric monodromy,} and considering the decomposition by the action of the covering transformation group $G$ on the direct image of the constant sheaf on $F_{\!h}$ (and applying Euler characteristic). Note that the stabilizer $G_v\sst G$ for $v\ins F_{\!h}$ may be nontrivial for instance on
\begin{equation*}
C_x:=\{x\eq0\}\cap\{h\eq1\}=\{x\eq0,\, y^bz\eq1\}\cong\C^*,
\end{equation*}
but this subvariety and its image $D_x$ in the quotient variety $V$ have Euler characteristic 0 (since $C_x\tos D_x$ is \'etale) and $C_x,C_y,C_z$ are mutually disjoint, hence every direct factor of the direct image has Euler characteristic independently of monodromy eigenvalues (where some direct factors are the zero-extension from the complement of $D_x$), see also the proof of \cite[Theorem 1]{EG} in the loop type case.
The assertion \eqref{2.11} does {\it not\one} necessarily hold unless $h$ is a nearly Brieskorn-Pham polynomial of loop type.
\sk
Note that $G$ is a subgroup generated by $T^d$ in \cite{BKL1}, \cite{BKL2}. This is possible only by employing the ``Grothendieck group" of complex varieties (or topological spaces) endowed with a finite cyclic group action and that of finite dimensional vector spaces endowed with a finite cyclic group action, although the term ``Grothendieck group" never appears in those papers.
\end{rem}

\section{Other examples} \label{S3}

In the case $e,p$ are fixed (and $e$ is not big), it is rather easy to calculate the right-hand sides of \eqref{2.2} and \eqref{2.5} by using Singular \cite{Sing} as follows.
\ms
\vbox{\small\tt\pv@LIB "gmssing.lib"; LIB "sing.lib"; ring R=0,(x,y,z),ds;@
\sk
\pv@int i,j,k,m,mu,d1,d2; poly a,b,s1,s2,h,B; d1=7; d2=d1+1;@
\sk
\pv@h=x3y+y5z+xz6; list sp=spectrum(h); m=size(sp[2]);@
\sk
\pv@for(i=1; i<=m; i++) {a=sp[1][i]+1; b=1-(d1*a-int(d1*a));@
\sk
\pv@for(j=0;j<d1; j++) {s1=s1+sp[2][i]*(a+(b+j)/d1-2)^2;}@
\sk
\pv@for(j=0;j<d2; j++) {s2=s2+sp[2][i]*(a+(b+j)/d2-2)^2;}@
\sk
\pv@B=B+sp[2][i]*(b^2-b+1/6); mu=mu+sp[2][i];} mu-milnor(h);@
\sk
\pv@sp[1][1]+1-4/1/d1; s2-s1-mu*(4-(8/1)/d1)/12; -B/d1/d2;@}
\msn
This is actually sufficient for a ``verification" of Hertling conjecture when Theorem~\ref{T1.1} is applicable. Employing it for \cite[Example 3.3]{BKL2} with {\small\tt\verb@h=x6y+y5z+z5@}, {\small\tt\verb@d1=8@}, it seems to give a new counterexample, since the last two outputs are both $1/720$. This agrees with other computations using the Steenbrink formula which is much faster. It is quite strange that this example does not seem to be mentioned explicitly as a counterexample in \cite[Example 3.3]{BKL2}. (Here the ``stabilizers" are not computed in $G$, but in the subgroup generated by $T^d$. This is possible since the ``Grothendieck group" is used in the most essential way.) This example can be extended to the family
\begin{equation*}
f^{(6)}_{e,p}=x^{6e}yw^{2e-1}\pl y^{6e-1}zw^{2e}\pl z^{6e-1}w^{2e+1}\pl\ga x^{8e}\pl\ga'y^{8e}\pl\ga''z^{8e}\pl w^{8e+p},
\end{equation*}
with $e,p\gess1$, $\ga,\ga',\ga''\ins\C^*$ sufficiently general. This is associated with a nearly Brieskorn-Pham polynomial of chain type $h$. We can compute $\mu_{f^{(6)}_{e,p}}\de_{f^{(6)}_{e,p}}$ at least for $e\less6$ with $p\eq1$ as follows. (Here {\small\tt\verb@maxe=6@} on the third line may be changed by {\small\tt\verb@maxe=5@}, since it takes rather long.)
\ms
\vbox{\tiny\tt\pv@LIB "linalg.lib"; ring R=0,(t),ds; int p,q,r,i,j,k,m,d1,de,maxe; number n,u; u=1;@
\sk
\pv@poly mu,f,a,b,c,s1,s2,h,Be,sp; matrix A[3][3]; A[1,2]=1; A[2,3]=1; matrix C[1][1];@
\sk
\pv@matrix B[3][1]=1,1,1; matrix D[3][1]; list W; maxe=6; for (p=1; p<=maxe; p++) {@
\sk
\pv@A[1,1]=6*p; A[2,2]=6*p-1; A[3,3]=6*p-1; C=transpose(B)*inverse(A)*B; f=C[1,1];@
\sk
\pv@n=4/number(f); if (number(int(n))==n && n>=6*p) {d1=int(n);  W[4]=int(det(A));@
\sk
\pv@D=inverse(A)*B; for(i=1; i<=3; i++) {W[i]=int(W[4]*D[i,1]);} m=W[4]; for(i=1;@
\sk
\pv@i<=3; i++) {m=gcd(m,W[i]);} for(i=1; i<=4; i++) {W[i]=W[i] div m; } sp=(t^W[4]-@
\sk
\pv@t^W[1])*(t^W[4]-t^W[2])*(t^W[4]-t^W[3])/(t^W[1]-1)/(t^W[2]-1)/(t^W[3]-1);@
\sk
\pv@list J; de=deg(sp); Be=0; mu=0; J[1]=0; for (i=2; i<= de; i++){J[i]=jet(sp,i);@
\sk
\pv@c=subst(J[i]-J[i-1],t,1); if (c!=0) {a=(u/W[4])*i; b=1-(d1*a-int(d1*a));@
\sk
\pv@Be=Be+c*(b^2-b+1/6); mu=mu+c;}} sprintf("e=
\msn
The outputs are 1/720, 3/5984, 1/4080, 7/48576, 9/95120, 11/164640 ...
\sk
On the other hand, using \cite[(3.4a)]{BKL2} (see also \eqref{3.3}), one can deduce the following.

\begin{thm} \label{T3.1}
There is the equality $\,\,\mu_{f^{(6)}_{e,p}}\de_{f^{(6)}_{e,p}}=\tfrac{1}{6\one{\cdot}\one8e(8e{+}p)}\bl(1\mi\tfrac{2}{6e{-}1}\br)>0$.
\end{thm}

\begin{proof}
Let $h\eq x^{6e}y\pl y^{6e-1}z\pl z^{6e-1}$. The weights of $x,y,z$ are given by $w_1\defs12e^2{-}6e{+}1$, $w_2\defs12e^2{-}4e$, $w_3\defs12e^2{-}2e$ all divided by $w_0\defs2(6e{-}1)^2e$, and the Milnor number $\mu_h$ is $216e^3{-}108e^2{+}24e{-}3$ so that $\mu_h{+}1{-}(6e{-}1)\eq(6e{-}1)^3$. One can verify that $dw_1/2e,dw_2/2e$ are coprime to $6e{-}1$ (since 12 is coprime to $6e{-}1$ for $dw_2/2e$), hence to $w_0/2e$, and so is $dw_3/2e(6e{-}1)$ to $w_0/2e(6e{-}1)$, where $d\eq8e$. The orders of $\bl[\tfrac{dw_1}{w_0}\br],\bl[\tfrac{dw_2}{w_0}\br],\bl[\tfrac{dw_3}{w_0}\br]\ins\Q/\Z$ are then respectively $(6e{-}1)^2$, $(6e{-}1)^2$, $6e{-}1$. Here $\{x\eq y\eq0,\,h\eq1\}$ consists of $6e{-}1$ points. By a similar argument to \cite[Example 3.3]{BKL2} (see also Remark~\ref{R3.1}), one can then express $\mu_{f'_e}\de_{f'_e}$ as in the theorem.
\end{proof}

One may verify that this is compatible with the above calculation for $e\less6$ by the following (where the first line of the above code should be put before it).
\ms
\vbox{\footnotesize\tt\pv@int e; for(e=1; e<=6; e++){(6*e-3/1)/(6*8*e*(8*e+1)*(6*e-1));}@}

\begin{rem}\label{R3.1}
Let $K_0^G({\rm Var}/\C)$ be the Grothendieck group of complex algebraic varieties endowed with an action of a (fixed) finite cyclic group $G$. It is also denoted by $K_0^T({\rm Var}/\C)$ when a generator $T$ of $G$ is chosen. We have a natural morphism of abelian groups to the Grothendieck group $K_0^G(\Q\h{-mod})$ of finite dimensional $\Q$-vector spaces endowed with an action of $G$ by using the Euler characteristic with compact supports $\chi_c$.
\sk
For $[(V,T)]\ins K_0^T(\Q\h{-mod})$ with $d$ a positive integer, we define the Bernoulli sum
\begin{equation*}
{\rm BS}_2^d(V,T):=\msum_{j=1}^m\,B_2(\{d\ga_j\}),
\end{equation*}
where the $e^{2\pi i\ga_j}$ are eigenvalues of $T$ on $V$ for $j\ins[1,m]$ with $m\defs\dim_{\Q}V$, and $\{\ga\}\defs\ga\mi\lfloor\ga\rfloor$. This is independent of the choice of a generator $T$, since $(V,T)$ is defined over $\Q$. It is denoted also by ${\rm BS}_2(V,T)$ if $d\eq1$. We verify that
\begin{equation}\label{3.1}
{\rm BS}_2^d(V,T)={\rm BS}_2(V,T^d).
\end{equation}
\sk
Let $h$ be a weighted homogeneous polynomial of $n'$ variables with weights $w_1,\dots,w_{n'}$, and $F_{\!h}\defs\{h\eq1\}\sst\C^{n'}$, the affine Milnor fiber. Let $T$ be the geometric monodromy defined by multiplication by $e^{2\pi iw_j}$ on the coordinate $x_j$ for $j\ins[1,n']$. Let $G$ be the finite cyclic group generated by $T$. The image of $[(F_{\!h},T)]\in K_0^T({\rm Var}/\C)$ in $K_0^T(\Q\h{-mod})$ by $\chi_c$ coincides with the one by the Euler characteristic $\chi$ without compact supports by duality, since the monodromy eigenvalues are roots of unity.
\sk
For $v\ins F_{\!h}$, let $G_v\sst G$ be the stabilizer of $v$. For a subgroup $G'\less G$, let $F_{\!h,G'}\sst F_{\!h}$ be the subset consisting of $v\ins F_{\!h}$ with $G_v\eq G'$. This gives a stratification of $F_{\!h}$ (considering intersections of the fixed parts $F_{\!h,g}\sst F_{\!h}$ by the action of $g\ins G$), where the smoothness of strata is unclear. Moreover $G/G'$ acts freely on $F_{\!h,G'}$, since $G$ is commutative. Let $F'_{\!h,G'}$ be the quotient of $F_{\!h,G'}$ by the action of $G/G'$. This gives a finite \'etale covering $\pi_{G'}\col F_{\!h,G'}\tos F'_{\!h,G'}$, since the action is fixed-point-free. Consider the direct image local system $L_{G'}\defs(\pi_{G'})_*\Q_{F_{\!h,G'}}$. It seems unclear whether this is a free $\Q_{F'_{\!h,G'}}[G/G']$-module, since there may be monodromies of local systems. However after taking $\chi_c$, we get a finite direct sum of copies of $(\Q[G/G'],G)$ possibly with negative rank. This can be verified by taking a co-\v Cech complex associated with a covering by small open subsets in the classical topology (employing some metric and restricting to the intersection with a sufficiently large closed weighted ball if necessary). Here we get a bounded complex which is quasi-isomorphic to $L_{G'}$ and whose components are zero-extensions of $\Q_U[G/G']$ with $U\sst F'_{\!h,G'}$ small open subsets. (Here one may use also a ``triangulation" of the Milnor fiber.) Note that the rank is given by $\chi_c(F'_{\!h,G'})$, which is equal to $|G/G'|^{-1}\chi_c(F_{\!h,G'})$, forgetting the action of $T$, since we consider the direct image of the constant sheaf. We thus get the equality in $K_0^G(\Q\h{-mod})$ (see \cite[Section 3.1]{BKL2} with $d\eq1$)\one:
\begin{equation}\label{3.2}
\chi_c(F_{\!h},G)=\msum_{G'\les G}\,|G/G'|^{-1}\chi_c(F_{\!h,G'})(\Q[G/G'],G).
\end{equation}
This can be used to calculate the characteristic polynomial of $T$ for $h$ associated with $f^{(6)}_{e,p}$ for $e\eq1$.
\sk
Combined with \eqref{2.7} and \eqref{3.1}, the above argument implies the equality (see \cite[(3.4a)]{BKL2})\one:
\begin{equation}\label{3.3}
{\rm BS}_2^d\bl(H^{n'-1}(F_{\!h}),T\br)=(-1)^{n'-1}\bl(\msum_{G'''\les G''}\,|G''/G'''|^{-2}\chi_c(F_{\!h,G'''})-1\br)\big/6,
\end{equation}
where $G''\less G$ is the subgroup generated by $T^d$ and $F_{\!h,G'''}$ is defined by replacing $G$ with $G''$ in the above construction. Note that the action of a generator of $G''/G'''$ on $\Q[G''/G''']$ can be expressed by a permutation matrix $A\eq(a_{i,j})$ with $a_{i,j}\eq\de_{j,i+1}$ for $i,j\ins\Z/r\Z$ and $r\defs|G''/G'''|$. Sometimes it is much easier to calculate $\chi_c(F_{\!h,G'''})$ than $\chi_c(F_{\!h,G'})$, for instance if $h$ is associated with $f^{(6)}_{e,p}$ for $e\eq1$ and $d$ is the degree of the lowest homogeneous part of $f^{(6)}_{e,p}$.
\end{rem}

\begin{dft} \label{D31}
A weighted homogeneous polynomial $\htt$ in $x,y,z,w$ with weights $\tfrac{r_1}{d},\tfrac{r_2}{d},\tfrac{r_3}{d},\tfrac{1}{d}$ is called a weighted homogenization of $h\ins\C[x,y,z]$ if $\htt|_{w=1}\eq h$, where $r_i\ins\Z_{>0}$. (This can be expressed explicitly by $\htt\eq h\bl(\tfrac{x}{w^{r_1}},\tfrac{y}{w^{r_2}},\tfrac{z}{w^{r_3}}\br)w^d$.)
\sk
A weighted homogeneous polynomial $f$ in $x,y,z,w$ with weights $\tfrac{r_1}{d},\tfrac{r_2}{d},\tfrac{r_3}{d},\tfrac{1}{d}$ is called a modified weighted homogenization of a weighted homogeneous polynomial $h$ in $x,y,z$ with an isolated singularity if $f\eq\htt\pl g$ with $\htt$ a weighted homogenization of $h$ and $f|_{w=1}$ is a semi-weighted-homogeneous deformation of $h$ (that is, $g|_{w=1}$ is a linear combination of monomials whose weighted degrees with respect to the weights for $h$ are greater than or equal to 1) and the singular locus of $f$ is the $w$-axis.
\end{dft}

\begin{ex} \label{E31}
Let $m\eq1,2,3$. Set $a\eq e$, $b\eq2e{-}1$, $c\eq2e$, $d\eq m(2e{+}1)$ for $e\ins\Z_{\ges3}$. Let $(r_1,r_2,r_3)\eq(1,1,1)$, $(4,2,1)$, $(6,3,2)$ for $m\eq1,2,3$ {\it respectively.} Put
\begin{equation} \label{3.4}
f^{(m)}_{e,p}\defs\htt\pl g\pl w^{d+p}\q\h{with}\q h\defs x^ay\pl y^bz\pl xz^c,
\end{equation}
where $\htt\pl g$ is a modified weighted homogenization of $h$ for the weights $\tfrac{r_1}{d},\tfrac{r_2}{d},\tfrac{r_3}{d},\tfrac{1}{d}$. We have
\begin{equation*}
\mu_{f^{(m)}_{e,p}}\de_{f^{(m)}_{e,p}}=(e^2\mi2e)\big/(6e^2\mi6e\pl3)d(d\pl p)>0
\end{equation*}
In the case $m\eq1$, this is shown in the proof of Theorem~\ref{T1}. For $m\eq2,3$, it is enough to verify that $2e^2\mi2e\pl1$ is coprime to $m$ (since $d\eq m(c{+}1)$) by computing $2e^2\mi2e\pl1$ mod $(m)$. (For $m\eq3$, we consider the cases where $e$ mod $(3)$ is $0,1,-1$.)
\end{ex}

\begin{ex} \label{E32}
Set $a\eq e$, $b\eq3e{-}2$, $c\eq2e$, $d\eq6e{+}2$ for $e\ins\Z_{\ges3}$, where $r_1,r_2,r_3$ are $6,2,1$. Define $f^{(4)}_{e,p}$ by the right-hand side of \eqref{3.4}, where $\htt\pl g$ is a modified weighted homogenization of $h$ for the weights $\tfrac{6}{d},\tfrac{2}{d},\tfrac{1}{d},\tfrac{1}{d}$. We have
\begin{equation*}
\mu_{f^{(4)}_{e,p}}\de_{f^{(4)}_{e,p}}=(e^2\mi2e)\big/(6e^2\mi6e\pl2)
d(d\pl p)>0.
\end{equation*}
Indeed, the geometric action of $T^d$ is expressed by the rational numbers
\begin{equation*}
\frac{18e^2{-}18e{+}2}{3e^2{-}3e{+}1},\q\frac{6e^2{-}2e{+}2}{3e^2{-}3e{+}1},\q\frac{6e^2{-}10e{+}6}{3e^2{-}3e{+}1},
\end{equation*}
more precisely, the action on each coordinate is given by multiplication by their exponential (after multiplied by $2\pi\sqrt{-1}$). We verify that every numerator is coprime to the common denominator. The Milnor number of $h$ is given by $9e^3\mi6e^2$. Applying \eqref{2.5} and \eqref{3.3}, we have
\begin{equation*}
\bl(1\mi(9e^3\mi6e^2\pl1)/(3e^2\mi3e\pl1)^2\big)/6=(e^2\mi2e)/(6e^2\mi6e\pl2).\end{equation*}
\end{ex}

\begin{ex} \label{E33}
Set $a\eq2e{+}2$, $b\eq3e{+}2$, $c\eq6e{+}5$, $d\eq6e{+}7$ for $e\ins\Z_{\ges1}\stm3\Z$, where $r_1,r_2,r_3$ are $2,2,1$. Define $f^{(5)}_{e,p}$ by the right-hand side of \eqref{3.4}, where $\htt\pl g$ is a modified weighted homogenization of $h$ for the weights $\tfrac{2}{d},\tfrac{2}{d},\tfrac{1}{d},\tfrac{1}{d}$. We have
\begin{equation*}
\mu_{f^{(5)}_{e,p}}\de_{f^{(5)}_{e,p}}=(3e^2\pl e\mi2)\big/(18e^2\pl24e\pl9)d(d\pl p)>0.
\end{equation*}
Indeed, the geometric action of $T^d$ is expressed by the rational numbers
\begin{equation*}
\frac{18e^2{+}21e{+}6}{6e^2{+}8e{+}3},\q\frac{12e^2{+}20e{+}9}{6e^2{+}8e{+}3},\q\frac{6e^2{+}7e{+}3}{6e^2{+}8e{+}3}.
\end{equation*}
We verify that the denominator and the numerators are coprime since $e\,{\notin}\,3\Z$. The Milnor number of $h$ is given by $36e^3\pl90e^2\pl74e\pl20$. Applying \eqref{2.5} and \eqref{3.3}, we have
\begin{equation*}
\begin{aligned}
&\bl(1\mi(36e^3\pl90e^2\pl74e\pl21)/(6e^2\pl8e\pl3)^2\big)/6\\
&=(3e^2\pl e\mi2)/(18e^2\pl24e\pl9).
\end{aligned}
\end{equation*}
\end{ex}

\begin{ex} \label{E34}
Set $a\eq4e{+}1$, $b\eq10e$, $c\eq20e{+}3$, $d\eq20e{+}5$ for $e\ins\Z_{\ges2}$, where $r_1,r_2,r_3$ are $4,2,1$. Put
\begin{equation} \label{3.5}
f^{(7)}_{e,p}\defs\htt\pl g\pl w^{d+p}\q\h{with}\q h\defs x^ay\pl y^bz\pl z^c,
\end{equation}
where $\htt\pl g$ is a modified weighted homogenization of $h$ for the weights $\tfrac{4}{d},\tfrac{2}{d},\tfrac{1}{d},\tfrac{1}{d}$. We have
\begin{equation*}
\mu_{f^{(7)}_{e,p}}\de_{f^{(7)}_{e,p}}=(10e\mi19)\big/(60e\pl9)d(d\pl p)>0.
\end{equation*}
Indeed, the geometric action of $T^d$ is expressed by the rational numbers
\begin{equation*}
\frac{100e^2{+}5e{-}1}{20e^2{+}3e},\q\frac{40e^2{+}14e{+}1}{20e^2{+}3e},\q\frac{20e{+}5}{20e{+}3}.
\end{equation*}
We verify that the denominator and numerator of each number are coprime. The Milnor number of $h$ is given by $800e^3\pl120e^2\pl20e\pl2$. Applying \eqref{2.5} and \eqref{3.3}, we have
\begin{equation*}
\begin{aligned}
&\bl(1\mi(800e^3\pl120e^2\pl20e\pl3\mi20e\mi3)/(20e^2{+}3e)^2\mi1/(20e\pl3)\big)/6\\
&=(10e\mi19)/(60e\pl9).
\end{aligned}
\end{equation*}
\end{ex}

\begin{ex} \label{E35}
Set $a\eq6e{+}1$, $b\eq21e$, $c\eq42e{+}5$, $d\eq42e{+}7$ for $e\ins\Z_{\ges1}\stm4\Z$, where $r_1,r_2,r_3$ are $6,2,1$. Define $f^{(8)}_{e,p}$ by the right-hand side of \eqref{3.5}, where $\htt\pl g$ is a modified weighted homogenization of $h$ for the weights $\tfrac{6}{d},\tfrac{2}{d},\tfrac{1}{d},\tfrac{1}{d}$. We have
\begin{equation*}
\mu_{f^{(8)}_{e,p}}\de_{f^{(8)}_{e,p}}=\begin{cases}(21e\mi5)\big/(126e\pl5)d(d\pl p)&\h{if}\,\,\,\,e\eq1,3\,\,\,{\rm mod}\,\,4,\\(21e\mi26)\big/(126e\pl5)d(d\pl p)&\h{if}\,\,\,\,e\eq2\,\,\,{\rm mod}\,\,4.\end{cases}
\end{equation*}
Indeed, the geometric action of $T^d$ is expressed by the rational numbers
\begin{equation*}
\frac{882e^2{+}63e{-}4}{126e^2{+}15e},\q\frac{252e^2{+}66e{+}4}{126e^2{+}15e},\q\frac{42e{+}7}{42e{+}5}.
\end{equation*}
We verify that the denominator and numerator of each number are coprime if $e\eq1,3$ mod~4, and the GCD of the denominator and numerator of the first two numbers is 2 if $e\eq2$ mod~4. The Milnor number of $h$ is given by $5292e^3\pl630e^2\pl42e\pl4$. Applying \eqref{2.5} and \eqref{3.3}, we have
\begin{equation*}
\begin{aligned}
&\bl(1\mi(5292e^3\pl630e^2\pl42e\pl5)/(126e^2{+}15e)^2\mi1/(42e\pl5)\big)/6\\
&=(21e\mi5)/(126e\pl15),\\
&\bl(1\mi4(5292e^3\pl630e^2\pl42e\pl5)/(126e^2{+}15e)^2\mi1/(42e\pl5)\big)/6\\
&=(21e\mi26)/(126e\pl15).
\end{aligned}
\end{equation*}
\end{ex}

\begin{rem}\label{R3.2}
The argument in this paper cannot be applied to the case $n\eq3$ (or more generally, $n$ odd), since the dimension of the eigenvalue 1 part of the Milnor cohomology is {\it increased\one} (not decreased) by 1, compared with the absolute value of the Euler characteristic, and the last assertion of \eqref{2.11} never holds for $n\eq3$ (or $n$ odd). Note also that the variance and $\al_{\mu}\mi\al_1$ (and also $\mu$) remain invariant by taking the Thom-Sebastiani sum of $f$ with $\msum_{j=1}^m\,y_j^2$ for any $m\gess1$ (see for instance \cite{SS}), and this produces counterexamples for any $n\gess5$.
\end{rem}

\begin{rem}\label{R3.3}
If we consider $f^{(1)\prime}_{e,p}\eq x^byw^{c-b}\pl y^azw^{c-a}\pl xz^c\pl\ga x^d\pl\ga'y^d\pl w^{d+p}$ with $a,b,c,d$ as in Theorem~\ref{T1}, then this does not give a counterexample. This might be viewed as an analog of ``isomer" in chemistry.
The polynomial in Theorem~\ref{T1} for $e\eq3$, $p\eq1$ seems to be the unique counterexample with degree at most 8 as far as examples are computed.
\end{rem}

\begin{rem}\label{R3.4}
The proofs of Theorems~\ref{T1} and \ref{T3.1} for $e\eq3$ and 1 respectively are essentially the same as in \cite{BKL1}, \cite{BKL2} except some clarifications of misleading statements or arguments. The remaining complicated theories and arguments in \cite{BKL2} seem totally useless for the {\it proof\one} of the counterexample for the moment.
\end{rem}

\end{document}